\documentclass[12pt,reqno]{amsart}
\usepackage{iftex}
\ifPDFTeX
  \usepackage[T1]{fontenc}
  \usepackage{lmodern}
\fi
\usepackage{amsfonts,amsthm,amsmath,amssymb,mathtools}
\allowdisplaybreaks[4]
\usepackage{indentfirst}
\usepackage{booktabs,enumitem}
\usepackage[unicode,hidelinks]{hyperref}
\hypersetup{
  pdftitle={Bijections and sign-reversing involutions for two Ramanujan corner identities},
  pdfauthor={Meng-Yao Li and Su-Ping Cui},
  pdfsubject={Integer partitions and combinatorial proofs},
  pdfkeywords={Integer partitions, corners, sign-reversing involutions, overpartitions, binary words}
}

\numberwithin{equation}{section}
\setlist[enumerate]{label=\textup{(\roman*)},leftmargin=2.35em,itemsep=1pt,topsep=3pt}
\theoremstyle{plain}
\newtheorem{theorem}{Theorem}[section]
\newtheorem{lemma}[theorem]{Lemma}

\newtheorem{proposition}[theorem]{Proposition}
\theoremstyle{definition}

\newtheorem{example}[theorem]{Example}

\newcommand{\A}{\mathcal A}
\newcommand{\C}{\mathcal C}
\newcommand{\HH}{\mathcal H}
\newcommand{\K}{\mathcal K}
\newcommand{\F}{\mathcal F}
\newcommand{\B}{\mathcal B}
\newcommand{\PP}{\mathcal P}
\newcommand{\DD}{\mathcal D}
\newcommand{\OO}{\mathbb O}
\newcommand{\EE}{\mathbb E}
\newcommand{\NN}{\mathbb N}
\newcommand{\ep}{\varepsilon}
\newcommand{\wt}{\operatorname{wt}}
\newcommand{\sg}{\operatorname{sgn}}
\newcommand{\inv}{\operatorname{inv}}
\newcommand{\ones}{\operatorname{ones}}
\newcommand{\mt}{\mathrel{\simeq_{\!s}}}
\newcommand{\mc}{\mathsf M}
\newcommand{\stair}{\mathcal S}
\newcommand{\emp}{\varnothing}
\newcommand{\dbl}{\mathbin{\sqcup}}
\newcommand{\doi}[1]{\href{https://doi.org/#1}{\textup{doi:}\nolinkurl{#1}}}

\begin{document}
\title[Bijections and involutions for Ramanujan corners]{Bijections and sign-reversing involutions\\ for two Ramanujan corner identities}

\author{Meng-Yao Li}
\address[M.-Y. Li]{School of Mathematical Sciences,
  Qufu Normal University,\newline Qufu 273165, P.R. China}
\email{mengyao\_li2026@163.com}

\author{Su-Ping Cui}
\address[S.-P. Cui]{School of Mathematical Sciences, Qufu Normal University,\newline Qufu 273165, P.R. China}
\email{jiayoucui@163.com}

\date{\today}

\begin{abstract}
Andrews and El Bachraoui decomposed two colored partition counts
into contributions from even and odd peaks. The corresponding
differences vanish outside three quadratic sequences. We give explicit
bijections for the sums and sign-reversing involutions on the corner
families for the differences. A common set of auxiliary partitions
serves both purposes. One choice of length parameter recovers the corner
arms. The other gives colored parts or, with the peak sign retained,
a family of boxed partitions. In the two-color case we reduce
these boxes to binary words and identify the surviving boxes explicitly.
In the three-color case we use Burson's modular diagrams.
Alternating paths recover the fixed corners and determine every
nonfixed corner's partner.
\end{abstract}


\maketitle

\section{The corner identities}\label{sec:main}

Andrews and El Bachraoui \cite[Theorems 5.3 and 6.9]{AE} found two
positive decompositions of colored partitions. Both relate a condition on the smallest part to a distinction
between even and odd peaks. Subtracting the odd-peak contribution from the
even-peak contribution gives the sparse differences in
\cite[Corollaries 5.5 and 6.11]{AE}. Burson's involutions explain their
supports on auxiliary overpartition sets. The question in
\cite[\S 12, p.~44]{AE} is how to realize the decompositions by
bijections and the differences by involutions on the original corners.

The intermediate partitions in our construction have two length
parameters $p$ and $m$. Their common base weight satisfies
\begin{equation}\label{eq:base}
 p+m(p+1)=m+p(m+1).
\end{equation}
On the left we retain the peak $p$ and absorb $m$ into the arms.
On the right we absorb $p$ and, for the positive decomposition, read
$m+1$ as the smallest part. With the sign $(-1)^p$ retained, the
same step produces a different cancellation. This gives a single
route from both corner families to boxed partitions.

\subsection{The objects}
For a partition $\lambda$, let $|\lambda|$ and $\ell(\lambda)$ denote
its size and length. Write $\delta_a=(a,a-1,\ldots,1)$,
$\delta_0=\emp$, and $T_a=a(a+1)/2$. In a partition, $b^j$ denotes
$j$ copies of the part $b$. Empty partitions are allowed throughout.

Fix $\ep\in\{0,1\}$. A corner consists of a peak $p\ge0$, two ordered
partitions $\lambda,\mu$ called arms, and the following decorations.
\begin{enumerate}
\item If $p$ is even, both arms have positive even parts at most $p$.
Attach independent staircases $\delta_a,\delta_b$ to the first and
second arms, respectively. When $p=0$ the arms are empty and both
staircases are still arbitrary.
\item If $p$ is odd, the arms have positive odd parts at most $p$.
There are no staircases. We set $a=b=0$ in the weight formula.
\item For $\ep=0$ put $C=\emp$. For $\ep=1$ choose a subset
$C\subseteq\{0,\ldots,p-1\}$, with $C=\emp$ for $p=0$.
The positive entries form a distinct tower. For $\ep=1$ and $p>0$
the entry $0$ is an optional mark. At odd peaks it distinguishes two
copies of the same restricted three-dimensional corner.
\end{enumerate}
The weight is
\[
 N=p+|\lambda|+|\mu|+T_a+T_b+\sum_{t\in C}t.
\]
Let $\A_{\ep,+}(N)$ and $\A_{\ep,-}(N)$ denote the even- and
odd-peak classes. For $t=0,1$ let $\A_\ep^{(t)}$ be their disjoint
union over all weights, with sign $(-1)^{tp}$.

The colored set $\C_\ep(N)$ consists of partitions of $N+1$.
Choose $s\ge1$ and take one red part $s$. Add the following parts
independently. These choices specify the entire partition.
\begin{enumerate}
\item a set of distinct red parts at least $s$,
\item for $\ep=1$, a set of distinct blue parts at least $s$,
\item a multiset of odd parts at least $2s-1$, colored blue for
$\ep=0$ and yellow for $\ep=1$.
\end{enumerate}
Thus $s$ is the smallest size. Its one or two red copies are
indistinguishable. Different colors may occur at the same size.
Give $\C_\ep=\bigsqcup_{N\ge0}\C_\ep(N)$ positive signs and shifted
weight $N$.

\begin{theorem}\label{thm:main}
For $\ep=0,1$ and $N\ge0$ there is an explicit bijection
\begin{equation}\label{eq:positive}
 \C_\ep(N)\longleftrightarrow \A_{\ep,+}(N)\dbl\A_{\ep,-}(N).
\end{equation}
There is a weight-preserving involution on $\A_\ep^{(1)}$ that
interchanges the two peak parities off its fixed points. For each
$j\ge0$ there is exactly one fixed corner in each applicable row
below, and there are no others.
\[
\begin{array}{ccc}
\toprule
 \ep & \text{Weight} & \text{Sign}\\
\midrule
 0 & 3j^2+2j & (-1)^j\\
 0 & 3j^2+4j+1 & (-1)^j\\
 1 & j(j+1) & (-1)^j\\
\bottomrule
\end{array}
\]
\end{theorem}

To state the numerical consequences, write $E_\ep(N),O_\ep(N)$ for
the sizes of the even- and odd-peak classes, respectively. The table uses the notation of \cite{AE} and suppresses $N$ in the last two columns.
\[
\begin{array}{cccc}
\toprule
 \ep & |\C_\ep(N)| & E_\ep & O_\ep\\
\midrule
 0&p_{2,do}(N+1)&e_{\triangle}&c_o\\
 1&p_{3,do}(N+1)&e_{3,\triangle}&2c_{3,o}\\
\bottomrule
\end{array}
\]
In particular, $|\C_\ep(N)|=E_\ep(N)+O_\ep(N)$. The signed result gives
\begin{align}
 e_{\triangle}(N)-c_o(N)
 &=p_{2,do}(N+1)-2c_o(N),\label{eq:two}\\*
 e_{3,\triangle}(N)-2c_{3,o}(N)
 &=p_{3,do}(N+1)-4c_{3,o}(N).\label{eq:three}
\end{align}
Each difference is the sign in the corresponding row of
Theorem~\ref{thm:main} at a listed weight and zero elsewhere.
Replacing the sum by the difference subtracts $2O_\ep(N)$.
The independent zero mark doubles $O_1(N)$ relative to $c_{3,o}(N)$,
which accounts for the coefficient $4$.

The algorithms follow finite alternating paths through auxiliary
objects. They compute the image of one corner without enumerating its
weight class. Examples~\ref{ex:one} and~\ref{ex:two} illustrate the paths.

\section{Signed matchings and partition operations}\label{sec:tools}

\subsection{Following a matching}
All sets carry a sign and a nonnegative integer weight, with finitely
many objects at each weight. Write $-Y$ for $Y$ with every sign
reversed. We write $X\mt Y$ when we specify a perfect matching of
$X\dbl(-Y)$ whose edges join equal weights and opposite signs.
In particular, an edge between the two sets joins objects with the
same \emph{original} sign. Edges within a set reverse its original
sign. This is the weightwise form of a signed bijection, or
sijection, in the terminology of Fischer and Konvalinka
\cite[\S 2]{FK}. Its composition is an instance of the
Garsia--Milne involution principle \cite{GM}.

\begin{lemma}[Path composition]\label{lem:path}
Specified matchings $X\mt Y$ and $Y\mt Z$ give a matching $X\mt Z$.
The construction commutes with disjoint unions over fixed parameters
and with adjoining unchanged factors whose weights add and signs
multiply.
\end{lemma}
\begin{proof}
Identify the two copies of each $Y$-object and retain both incident
edges, even when they are parallel. The exterior vertices in $X$ and
$Z$ have degree one. Interior vertices have degree two. In a fixed
weight the graph is finite, so the component of an exterior vertex
is a path to a second exterior vertex. A path of $h$ edges makes $h$
sign changes along its edges and $h-1$ changes of sign convention at
interior vertices. Its exterior signs are therefore opposite. Tracing
the same path backwards proves reversibility. Unchanged factors and
fixed parameters can be carried along each path.
\end{proof}

In a chain of matchings we distinguish all intermediate layers, even
if some have identical descriptions. We use the operations in the
order given. At each interior vertex take the edge of the other
matching. An internal edge can send the walk back toward the layer
from which it came. A reversed matching uses the very same edges,
with the two sides interchanged.

\subsection{Two switches and a multiplicity rule}
Write $\NN=\{1,2,\ldots\}$ and let $\OO,\EE$ denote its odd and even
subsets. We use $I_{\le a}$ and $I_{\ge a}$ for restrictions,
$2I=\{2i:i\in I\}$, and $[a]=\{1,\ldots,a\}$, empty for $a\le0$.
For $\sigma\in\{+1,-1\}$, let $\PP_\sigma(I)$ and $\DD_\sigma(I)$ be
the sets of ordinary and distinct-part partitions on $I$, respectively,
with sign $\sigma^{\ell(\lambda)}$ and weight $|\lambda|$.
Each factor has its own label, called a slot. We use the same subscripts to restrict a slot to a range of part sizes. Splitting a slot along
disjoint ranges and joining the resulting slots are inverse operations.
Let $\mathbf1$ consist of one positive object of weight zero.

Our two elementary matchings are
\begin{align}
 \PP_\sigma(I)\times\DD_{-\sigma}(I)&\mt\mathbf1,\label{eq:s1}\\
 \DD_+(I)\times\DD_-(I)&\mt\DD_-(2I).\label{eq:s2}
\end{align}
For \eqref{eq:s1}, choose the smallest size present. If it occurs in
the distinct slot, move it to the ordinary slot. Otherwise move one
copy in the opposite direction. The size remains present and its
membership in the distinct slot changes, so the operation undoes
itself and switches the sign. Link the empty pair to $\mathbf1$.

For \eqref{eq:s2}, move the smallest size present in exactly one slot
to the other slot. If there is no such size, the two slots coincide.
Replace each pair of copies of $i$ by a negative part $2i$ and link
the record to its image on the other side. This rule preserves the
original sign across the two sides. In particular, when \eqref{eq:s1}
is used backwards, the single object connects to the empty pair.
All nonempty pairs are matched on the enlarged side.

We also use the ordinary sign- and weight-preserving bijection
\begin{equation}\label{eq:parity}
 \PP_+(2I)\times\DD_\sigma(I)\longleftrightarrow\PP_\sigma(I).
\end{equation}
For each $i\in I$, replace $a_i$ copies of $2i$ and $b_i\in\{0,1\}$
copies of $i$ by $2a_i+b_i$ copies of $i$. The sign agrees because
$\sigma^{2a_i+b_i}=\sigma^{b_i}$.

\subsection{Marked conjugation}
The next bijection combines conjugation with the insertion of
Joichi and Stanton \cite{JS}. We include the affine weights and the
two signs used below.

\begin{lemma}\label{lem:mc}
Let $b,d\ge1$ and $c\ge0$ be integers and $\sigma,\tau\in\{+1,-1\}$. For each length $\ell\ge0$
take a partition $V$ on $d[\ell]=\{d,2d,\ldots,\ell d\}$ and a subset
$S\subseteq\{0,\ldots,\ell-1\}$. Give $(\ell,V,S)$ weight and sign
\[
 b\ell+|V|+\sum_{j\in S}(c+dj),\qquad \sigma^\ell\tau^{|S|}.
\]
There is a sign- and weight-preserving bijection $\mc_{b,d,c}$ from
the union over $\ell$ to
\begin{equation}\label{eq:mc}
 \PP_\sigma(\{b+di:i\ge0\})\times
 \DD_{\sigma\tau}(\{b+c+di:i\ge0\}).
\end{equation}
If $S$ must be empty, omit the second factor.
\end{lemma}
\begin{proof}
Divide the parts of $V$ by $d$, conjugate, pad with zeros and list the
row lengths as $r_1\le\cdots\le r_\ell$. Put
\[
 M=\{\ell-j:j\in S\},\qquad t_i=r_i+\#\{h\in M:h<i\}.
\]
For $i\notin M$ output $b+dt_i$ in the ordinary slot. For $i\in M$
output $b+c+dt_i$ in the distinct slot. The $t_i$ increase weakly
and increase strictly just after a mark. Thus the marked values are
distinct, and a mark is last among equal $t_i$. Moreover
\[
 \sum_i(t_i-r_i)=\sum_{h\in M}(\ell-h)=\sum_{j\in S}j.
\]
The weight follows, and the signs multiply to
$\sigma^{\ell-|S|}(\sigma\tau)^{|S|}$.

Conversely, $\ell$ is the total number of output parts. Recover each
$t_i$ using its slot, sort the values and put a marked value last
in a tie. Subtract the number of earlier marks from each value.
A drop cannot occur, since every mark forces a strict increase before
the next row. The first value, if present, is nonnegative. The
recovered list therefore gives $V$ by undoing padding, conjugation
and scaling. The marked positions give $S$. This works also for
$c=0$ and $\ell=0$.
\end{proof}

For instance, take $(b,d,c)=(2,1,0)$, $\ell=3$, $V=(2,1)$ and
$S=\{0,2\}$. The lists $r=(0,1,2)$ and $t=(0,2,3)$ give the
ordinary part $4$ and the marked parts $2,5$. Both weights are $11$.
The zero index is recorded by the mark on the last row.

\subsection{Staircases}
Let $\stair=\{\delta_a:a\ge0\}$ have positive signs and weights $T_a$.
We require the following specific matching.
\begin{lemma}\label{lem:stair}
There is a matching
$\PP_+(\OO)\times\DD_-(\EE)\mt\stair$.
\end{lemma}
\begin{proof}
We first specify the runner convention for the classical $2$-core
and ordered $2$-quotient bijection \cite[\S 2.7]{JK}. For a partition
$\lambda$ append zeros and put $B=\{\lambda_i-i:i\ge1\}$. On runner
$e\in\{0,1\}$ list the numbers $(b-e)/2$ for $b\in B$ of parity $e$
in decreasing order $x_{e,1},x_{e,2},\ldots$. They eventually equal
$c_e-j$ in position $j$. For large $M$, the $2M$ elements of $B$
at least $-2M$ split into $M+c_0$ and $M+c_1$ elements. Hence
$c_0+c_1=0$. The differences
$\xi_{e,j}=x_{e,j}-(c_e-j)$ decrease weakly to zero.

Replace the entries on runner $e$ by $c_e-j$. Merging the two
runners in the original scale gives
\[
 \{a-1,a-3,\ldots,1-a\}\ \cup\ \{-a-1,-a-2,\ldots\},\qquad
 a=\begin{cases}2c_0-1&c_0>0,\\-2c_0&c_0\le0.\end{cases}
\]
The first block is empty for $a=0$. This is the beta set of
$\delta_a$. Conversely, $c_0=(a+1)/2$ for odd $a$ and $c_0=-a/2$ for even $a$, with $c_1=-c_0$.
Restoring the displacements $\xi_0,\xi_1$ gives the inverse.
Comparing the finite sums of beta numbers $\ge -2M$ before and
after packing gives
\begin{equation}\label{eq:core}
 |\lambda|=T_a+2|\xi_0|+2|\xi_1|.
\end{equation}

Now insert $\PP_+(\EE)\times\DD_-(\EE)$ by reversing
\eqref{eq:s1}. Join the ordinary slots to form $\lambda$ and apply
\eqref{eq:core}. Double the parts of both quotient partitions.
Use \eqref{eq:s1} first on $2\xi_0$ and the original distinct slot,
then on $2\xi_1$ and the inserted distinct slot. The remaining
object is $\delta_a$.
\end{proof}

\section{A common model and the positive bijections}\label{sec:positive}

Let $\HH_\ep^{(t)}$ consist of records
$(p,m,C;U,V,A,D,R)$ with $p,m\ge0$ and $C$ as in
Section~\ref{sec:main}. The five partition slots are
\begin{equation}\label{eq:slots}
\begin{array}{c@{\qquad}ccccc}
\toprule
 \text{Slot}&U&V&A&D&R\\
\midrule
 \text{Range}&\PP_+([p])&\PP_+(2[m])&
 \DD_-(\OO_{\le2m-1})&\DD_-(\EE)&\PP_+(\OO)\\
\bottomrule
\end{array}
\end{equation}
The weight and sign are
\begin{align*}
 &p+m(p+1)+\sum_{i\in C}i+|U|+|V|+|A|+|D|+|R|,\\
 &(-1)^{tp+\ell(A)+\ell(D)}.
\end{align*}
In particular, $\HH_\ep^{(0)}$ still carries the two local signs.
The base weight bounds $p$ and $m$ separately. All slots have positive
parts and $C$ has at most one zero. These conditions ensure finite
weight fibers.

\begin{lemma}[Retaining the peak]\label{lem:arms}
For $t=0,1$ there is a matching
$\alpha_t:\HH_\ep^{(t)}\mt\A_\ep^{(t)}$ preserving $p$ and $C$.
\end{lemma}
\begin{proof}
Write the parts of $A$ as $1+2j$ and use their indices as marks.
Apply $\mc_{p+1,2,1}$ to $m,V$ and these marks, with
$(\sigma,\tau)=(+,-)$. The term $m(p+1)$ has now been absorbed.
The two new slots are
\[
 X\in\PP_+(\{p+1,p+3,\ldots\}),\qquad
 Y\in\DD_-(\{p+2,p+4,\ldots\}).
\]
Use \eqref{eq:s1} on the even parts of $U$ and $D_{\le p}$.

\smallskip\noindent
\emph{Odd peak.}
Cancel $X$ against $D_{\ge p+1}$, then $Y$ against $R_{\ge p+2}$
by \eqref{eq:s1}. The odd parts of $U$ give the first arm, and
$R_{\le p}$ gives the second.

\smallskip\noindent
\emph{Even peak.}
Join the odd parts of $U$ to $X$, writing the result as $X'$.
Process the following two pairs in the indicated order.
\[
 (R,D_{\ge p+2}),\qquad (X',Y).
\]
Each belongs to $\PP_+(\OO)\times\DD_-(\EE_{\ge p+2})$.
For each pair insert
$\PP_+(\EE_{\le p})\times\DD_-(\EE_{\le p})$
by the reverse of \eqref{eq:s1}. Reserve the inserted ordinary
slot for the arm. Join the two distinct slots and apply
Lemma~\ref{lem:stair} to the odd partition and this full distinct
even partition. The resulting staircase decorates the reserved arm.
The first pair gives the first arm and decoration, the second pair
the second. This convention also applies for $p=0$.

Neither branch changes $p$ or $C$, so $(-1)^{tp}$ is carried through
unchanged.
\end{proof}

\begin{lemma}[Retaining the smallest part]\label{lem:color}
There is a matching $\beta:\HH_\ep^{(0)}\mt\C_\ep$.
\end{lemma}
\begin{proof}
Use the right side of \eqref{eq:base}. Apply $\mc_{m+1,1,0}$ to
$(p,U,C)$ with $(\sigma,\tau)=(+,+)$. The remaining base is $m$.
Writing $s=m+1$, we obtain
\[
 P\in\PP_+(\NN_{\ge s}),\qquad
 Q\in\DD_+(\NN_{\ge s})\quad(\ep=1).
\]
Here and below a slot qualified by $\ep=1$ is omitted for $\ep=0$.
Cancel $A$ against $R_{\le2m-1}$, then $V$ against $D_{\le2m}$.
Split $P$ by the inverse of \eqref{eq:parity}. Its ordinary slot
has even parts at least $2s$ and cancels against the rest of $D$.
Its distinct slot supplies the additional red parts. Color $Q$ blue
when present. The rest of $R$ has odd parts at least
$2m+1=2s-1$ and supplies the unrestricted color.

Insert a red $s$. Its shifted contribution $s-1$ is the old base $m$.
Conversely, the smallest part gives $s$, and deleting one red copy
of $s$ is unambiguous even when two occur. The remaining colors
recover the three slots just described, with $Q$ omitted if necessary.
\end{proof}

Reverse $\beta$ and compose it with $\alpha_0$. In
$\C_\ep\dbl(-\A_\ep^{(0)})$ each family has constant sign and the
signs differ. Every path must therefore connect the two families.
Lemma~\ref{lem:path} proves \eqref{eq:positive}, including the
inverse algorithm.

\section{From signed corners to boxed partitions}\label{sec:boxed}

A box is a pair $(n,\pi)$ with $n\ge0$. Its unmarked parts are odd
and at most $2n+1$. For $\ep=1$ there is also a distinct slot of
marked odd parts at most $2n-1$. Marked and unmarked copies of the
same size may coexist. We write a mark as an overline on the first
copy. The box weight is $B=n+|\pi|$ and the sign is
$(-1)^{\ell(\pi)}$, counting all copies. Let $\K_\ep$ denote the
boxes with $B$ even, equipped with weight $B/2$.

\begin{lemma}\label{lem:box}
There is a matching $\gamma:\HH_\ep^{(1)}\mt\K_\ep$.
\end{lemma}
\begin{proof}
We give the intermediate slots explicitly. A subscript on a set of
sizes applies to each part in that slot.

\smallskip\noindent
\emph{Step 1. Absorb the peak.}
Apply $\mc_{m+1,1,0}$ to $(p,U,C)$ as in Lemma~\ref{lem:color}, now
with $(\sigma,\tau)=(-,+)$. The two output slots have negative
parts because $\sigma=\sigma\tau=-1$. The base is $m$.
Transform $R$ into a positive distinct partition on $\NN$ by
Glaisher's bijection \cite{Glaisher}. If the multiplicity of the odd
size $i$ is $\sum_{h\in H_i}2^h$, take one $2^hi$ for each $h\in H_i$.
Unique factorization into an odd number and a power of two gives
the inverse. Cancel its parts at least $m+1$ against the new ordinary
negative slot by \eqref{eq:s1}. Combine its smaller parts with $V$
by \eqref{eq:parity}. The remaining slots are
\begin{equation}\label{eq:half}
 \PP_+([m]),\quad \DD_-(\OO_{\le2m-1}),\quad
 \DD_-(\EE),\quad \DD_-(\NN_{\ge m+1})\ \ (\ep=1).
\end{equation}

\smallskip\noindent
\emph{Step 2. Double the scale and separate the odd parts.}
Double the base and every part size. In this scale we follow only
edges of even total weight. Reverse \eqref{eq:s2} on the second
slot of \eqref{eq:half}, now supported on $2\OO_{\le2m-1}$.
This gives two distinct slots of small odd parts with opposite signs.
Insert $\PP_+(\OO_{\ge2m+1})\times\DD_-(\OO_{\ge2m+1})$ by the
reverse of \eqref{eq:s1}. Join the two negative odd slots. At base
$2m$ the complete record now has slots
\begin{equation}\label{eq:double}
\begin{array}{lll}
 L\in\PP_+(2[m]), & J\in\DD_+(\OO_{\le2m-1}),&
 G\in\DD_-(\OO),\\
 X\in\PP_+(\OO_{\ge2m+1}),&
 D'\in\DD_-(4\NN),&
 Y\in\DD_-(\EE_{\ge2m+2})\quad(\ep=1).
\end{array}
\end{equation}
In particular, $Y$ comes directly from doubling the optional slot
in \eqref{eq:half}.

\smallskip\noindent
\emph{Step 3. Introduce the box parameter.}
Apply $\mc_{2m+1,2,1}^{-1}$ with $(\sigma,\tau)=(+,-)$ to $X$ and,
when present, $Y$. The resulting length $n$ contributes $n(2m+1)$.
The other outputs are $V'\in\PP_+(2[n])$ and, when $\ep=1$, a slot
$Z\in\DD_-(\OO_{\le2n-1})$ obtained by reading each mark $j$ as
$2j+1$. Keep $Z$ separate until the end.

\smallskip\noindent
\emph{Step 4. Absorb the old parameter.}
Use the identity
\begin{equation}\label{eq:swap}
 2m+n(2m+1)=n+m(2n+2).
\end{equation}
Apply $\mc_{2n+2,2,1}$ with $(\sigma,\tau)=(+,+)$ to $m,L$ and
the indices $(i-1)/2$ of $i\in J$. The new ordinary slot starts
at $2n+2$ and joins $V'$ to give $\PP_+(\EE)$. The distinct output
is $\DD_+(\OO_{\ge2n+3})$. Thus at base $n$ we have
\begin{equation}\label{eq:last}
 \PP_+(\EE),\quad\DD_+(\OO_{\ge2n+3}),\quad
 G,\quad D',\quad Z\ \ (\ep=1).
\end{equation}

\smallskip\noindent
\emph{Step 5. Read the parts.}
Cancel the multiples of four in the ordinary slot against $D'$.
Use \eqref{eq:s2} on the positive distinct odd slot and $G_{\ge2n+3}$,
then cancel the resulting negative slot on $2\OO_{\ge2n+3}$ against
the matching range in the ordinary slot. What remains, apart from
$Z$, is
\[
 \PP_+(2\OO_{\le2n+1})\times\DD_-(\OO_{\le2n+1}).
\]
By \eqref{eq:parity} with $\sigma=-1$, this is the ordinary negative
slot on the odd sizes at most $2n+1$. With $Z$ as the marked slot,
the total sign is $(-1)^{\ell(\pi)}$.

All operations after doubling preserve the doubled weight. Some
enlarged layers allow odd weights, but no edge joins the two
parities. Restricting every layer to its even part and dividing
its weight by two therefore gives the required matching.
The base terms in \eqref{eq:base} and \eqref{eq:swap} bound the
active length parameters, so all layers have finite weight fibers.
\end{proof}

\section{A binary-word involution for the two-color boxes}\label{sec:words}

For $(n,\pi)\in\K_0$ write a binary word $w$ with $n$ zeros. For
each part $2i+1$ put a one in the gap having exactly $i$ zeros to its
right, including the end gaps (which coincide for $n=0$). This is a bijection because the
multiplicities determine the numbers of ones in the gaps. If $L$ is
the word length, $\ones(w)$ the number of ones, and $\inv(w)$ the
number of pairs $i<j$ with $w_i=1,w_j=0$, then
\[
 B=L+2\inv(w),\qquad \sg(w)=(-1)^{\ones(w)}.
\]
Thus $L$ is even and the weight on $\K_0$ is $L/2+\inv(w)$.
We first pair some words of the same length. The others admit a
shorter encoding on which a second involution can change the length.

\begin{lemma}\label{lem:peel}
There is a weight-preserving, sign-reversing pairing of a subset
of the even-length words. The remaining words are in sign- and
weight-preserving bijection with all binary words
$v=v_0\cdots v_{m-1}$ carrying sign $(-1)^{\ones(v)}$ and weight
\begin{equation}\label{eq:wordweight}
 W(v)=m+\sum_{i=0}^{m-1}(2i+1)v_i .
\end{equation}
\end{lemma}
\begin{proof}
At any positive even length $L$ the following four forms partition the
words, where $u$ has length $L-2$.
\[
\begin{array}{cll}
\toprule
 \text{Form}&\text{Action}&\text{Inversion number}\\
\midrule
 01u & \text{pair with }1u1 &\inv(u)+\#\{\text{zeros in }u\}\\
 1u1 & \text{pair with }01u &\inv(u)+\#\{\text{zeros in }u\}\\
 00u & \text{record }0\text{ and continue with }u &\inv(u)\\
 1u0 & \text{record }1\text{ and continue with }u &\inv(u)+L-1\\
\bottomrule
\end{array}
\]
In the last row the initial one contributes one inversion for each
zero of $u$ and one for the final zero. Each one of $u$ contributes
one further inversion with the final zero. This gives $L-1$ new
inversions in all.

At the first pairing step, exchange the indicated forms and restore
all earlier operations in reverse order. Both members of the pair
have the same length and inversion number and their numbers of ones
differ by one. Restoring a common outer operation preserves these
properties. The stopping point is the same on the return walk.

If the empty word is reached, read the recorded bits in reverse
order to obtain $v$. Conversely, define $E(v)$ by starting with the
empty word and reading $v$ from left to right. Replace the current
word $u$ by $00u$ for a zero and by $1u0$ for a one. This reconstructs
precisely the words that reach the empty word. At bit $i$ the new
length is $2i+2$, so a one adds $2i+1$ inversions and one negative
factor. The final length is $2m$, giving \eqref{eq:wordweight}.
\end{proof}

At fixed length $2m$ this cancellation realizes the even case of
the finite Gauss identity
\[
 \sum_{|w|=2m}(-1)^{\ones(w)}q^{\inv(w)}
   =\prod_{i=0}^{m-1}(1-q^{2i+1}).
\]
For an involution using Ferrers diagrams see Chen, Hou and Lascoux
\cite{CHL}. Here the order of the remaining bits is useful for the
next step.

\begin{lemma}\label{lem:phi}
There is an involution $\phi$ on all binary words preserving
\eqref{eq:wordweight} and reversing sign except on
$0^j1^j$ and $0^{j+1}1^j$ for $j\ge0$.
\end{lemma}
\begin{proof}
Strip off an initial zero and a final one as long as both are present
in those positions. On the word left over, fix $\emp$ and $0$ and
apply the following exchanges in all other cases.
\begin{align*}
 0^{a+2}&\longleftrightarrow 10^a &&(a\ge0),\\
 1u&\longleftrightarrow 0u0 &&(u\text{ contains a one}).
\end{align*}
Restore the stripped pairs. These exchanges exhaust the nonfixed cases. A word starting
in one uses the first rule if that one is unique and the second
rule otherwise. A remaining word starting in
zero must end in zero.
Neither exchange creates a new outer pair of the form $0\cdots1$.
Consequently the inverse strips exactly the same number of pairs,
even when the inner word has changed length.

For a word $v$ of length $m$ put
\[
 A(v)=m+\ones(v),\qquad J(v)=\sum_{i=0}^{m-1}i v_i .
\]
Each exchange trades one unit of length for a one in position zero,
leaving other ones at their old indices. It preserves $A,J$ and
reverses the sign. Restoring any one pair obeys
\[
 A(0v1)=A(v)+3,\qquad J(0v1)=J(v)+A(v)+1.
\]
Indeed, the internal ones move right by one position and the last
one has index $m+1$. Hence $A,J$ still agree on both images after
all restorations, and the signs are still opposite. In particular
$W=A+2J$ is preserved. The fixed words arise by restoring pairs to
$\emp$ or $0$, as claimed.
\end{proof}

\begin{proposition}\label{prop:k0}
The two-color boxes $\K_0$ have a sign-reversing involution off
precisely the following two families.
\begin{equation}\label{eq:k0fixed}
 \bigl(3j,((6j+1)^j)\bigr),\qquad
 \bigl(3j+2,((6j+5)^j)\bigr)\qquad(j\ge0).
\end{equation}
Their weights are $3j^2+2j$ and $3j^2+4j+1$, respectively, and their
signs are $(-1)^j$.
\end{proposition}
\begin{proof}
Use the pairing of Lemma~\ref{lem:peel} wherever it applies. On its
complement send $E(v)$ to $E(\phi(v))$. Both domains are invariant.
The two surviving words expand to
\[
 E(0^j1^j)=1^j0^{3j},\qquad
 E(0^{j+1}1^j)=1^j0^{3j+2}.
\]
Counting zeros to the right of each one gives \eqref{eq:k0fixed}.
Halving the two box weights gives
\[
 \frac{3j+j(6j+1)}2=3j^2+2j,\qquad
 \frac{3j+2+j(6j+5)}2=3j^2+4j+1.\qedhere
\]
\end{proof}

For example, $01$ and $001$ in the shorter encoding give the boxes
$(3,(7))$ and $(5,(11))$ of weights $5$ and $8$. They have negative
sign. Section~\ref{sec:modular} relates these families to the
$3$-modular boxes of \cite[Corollary 5.5]{AE}.

\section{The terminal objects and the corner maps}\label{sec:paths}

\subsection{The three-color boxes}\label{sec:modular}
For integers $d>r\ge1$ write $\B_{d,r}$ for pairs $(k,\pi)$ with
$k\ge0$ and parts $da+r$, $0\le a\le k$. The first occurrence of
each size with $a<k$ may be marked. The weight and sign are
\[
 rk+|\pi|,\qquad (-1)^{\ell(\pi)}.
\]
Write $\B_{d,r}(M)$ for its weight-$M$ subset, empty for $M<0$.
The rectangle form of Burson's construction
\cite[\S\S 3--5]{Burson}, proved in Appendix~\ref{app:rectangle},
leaves exactly the unmarked pairs
\begin{equation}\label{eq:modfixed}
 (j,((dj+r)^j)),\qquad \wt=dj^2+2rj,\qquad \sg=(-1)^j.
\end{equation}
For $\K_1$ we need $\B_{2,1}(2N)$, with weight divided by two.
The surviving boxes are $(j,((2j+1)^j))$, of weight $j(j+1)$ and
sign $(-1)^j$. Weight preservation allows the restriction to even
box weight.

For comparison, the two modular sets of \cite[Corollary 5.5]{AE}
at weight $N$ are
\[
 \B_{3,1}(N)\dbl\B_{3,2}(N-1).
\]
The second summand has shifted weight $2k+|\pi|+1$. By
\eqref{eq:modfixed} their surviving objects have the same signs and
weights as the two rows of \eqref{eq:k0fixed}. Pairing the two
surviving families by $j$ and using the involutions on their
complements gives a signed matching from the two-color boxes
to this disjoint union. This comparison also explains why
$(3,(7))\in\K_0$ and $(1,(4))\in\B_{3,1}(5)$ represent the
same contribution at weight $5$.

\subsection{Returning to the corners}
\begin{proof}[Proof of Theorem~\ref{thm:main}]
Section~\ref{sec:positive} proved the bijections. For the signed
claim, let $\F_\ep$ be a labeled copy of the fixed boxes just found,
with their \emph{original} weights on $\K_\ep$ and their original
signs. Define a matching $\eta:\K_\ep\mt\F_\ep$ by joining nonfixed
boxes in pairs under their involution, and joining a fixed box to
its copy in $-\F_\ep$. The exterior minus sign occurs once.

The successive matchings are
\begin{equation}\label{eq:chain}
 \A_\ep^{(1)}
 \ \xleftrightarrow{\ \alpha_1\ }\ \HH_\ep^{(1)}
 \ \xleftrightarrow{\ \gamma\ }\ \K_\ep
 \ \xleftrightarrow{\ \eta\ }\ \F_\ep .
\end{equation}
Each arrow denotes a signed matching, so an edge may stay in one
layer. Starting at a corner, take its unique incident edge. At
every interior vertex take the other edge. If the walk ends at a
second corner, return that corner. If it ends in $-\F_\ep$, fix the
starting corner.

By Lemma~\ref{lem:path} the walk terminates and preserves weight.
A path between corners reverses the peak sign and gives the inverse
pair on reversal. To see that every fixed-box label accounts for
one fixed corner, observe that
\[
 3j^2+2j<3j^2+4j+1<3(j+1)^2+2(j+1).
\]
Also $j(j+1)$ is strictly increasing on the nonnegative integers.
For either value of $\ep$ there is at most one terminal vertex at
any weight. It cannot be paired with another terminal vertex, so
its unique path ends at a corner. The sign of this corner equals
the sign of the label in $\F_\ep$, since the exterior endpoint
belongs to $-\F_\ep$. This proves both the count and the signs
of all fixed corners.
\end{proof}

\begin{example}[The two-color maps at weight one]\label{ex:one}
Write $D_1,D_2$ for the peak-zero corners with a single $\delta_1$
on the first or second arm, respectively, and $P$ for the peak-one
corner with empty arms. Subscripts on parts denote red or blue.
The two constructions give
\[
\begin{array}{ccc}
\toprule
 \text{Corner}&\text{Colored image of size }2&\text{Involution image}\\
\midrule
 D_1&(1_{\rm r},1_{\rm b})&P\\
 D_2&(2_{\rm r})&D_2\\
 P&(1_{\rm r},1_{\rm r})&D_1\\
\bottomrule
\end{array}
\]
Indeed, under the reversed $\alpha_t$ the records for $D_1,D_2,P$
have, respectively, $R=(1)$, $m=1$, and $p=1$, with all other data
empty or zero. This gives the middle column by $\beta$. For the signed
map, starting at $P$, Step 1 of Lemma~\ref{lem:box} moves its negative
part $1$ into the distinct slot obtained from $R$. Undoing Glaisher's map and marked
conjugation gives $R=(1)$ and $p=m=0$, reaching $D_1$.
The remaining corner $D_2$ is fixed.
\end{example}

\begin{example}[Recovering a negative fixed corner]\label{ex:two}
Take $\ep=1$ and $N=2$. The only fixed box is $(1,(3))$.
The following is its reverse path in \eqref{eq:chain}, with each
of $\alpha_1,\gamma,\eta$ treated as a single matching. For an
$\HH$-record we list $(p,m)$ and only the nonempty slots or marks.
The right column specifies the matching used to enter the row.
\[
\begin{array}{clc}
\toprule
 \text{Layer}&\text{Record}&\text{Incoming edge}\\
\midrule
 -\F_1 & \text{label of }(1,(3)) & \text{start}\\
 \K_1 &(1,(3))&\eta\\
 \HH_1^{(1)} &(0,1),\ A=(1)&\gamma\\
 \HH_1^{(1)} &(0,2)&\alpha_1\\
 \K_1 &(0,(1^4))&\gamma\\
 \K_1 &(3,(1))&\eta\\
 \K_1 &(4,\emp)&\gamma\\
 \K_1 &(3,(\overline1))&\eta\\
 \K_1 &(2,(\overline1,1))&\gamma\\
 \K_1 &(1,(\overline1,1,1))&\eta\\
 \HH_1^{(1)} &(1,0),\ U=(1),\ C=\{0\}&\gamma\\
 \A_1^{(1)} &p=1,\ \lambda=(1),\ \mu=\emp,\ C=\{0\}&\alpha_1\\
\bottomrule
\end{array}
\]
For instance, the edge from $(4,\emp)$ to $(3,(\overline1))$
is the empty-row boundary case in Appendix~\ref{app:rectangle}.
The box parameter changes, while $n+|\pi|=4$ throughout the box
layer. The final corner has weight $1+1+0=2$ and sign $-1$.
\end{example}

\appendix
\section{The rectangle involution for modular boxes}\label{app:rectangle}

Here we give a coordinate version of Burson's diagram argument
\cite[\S\S 3--4 and Theorem 5.2]{Burson}. Keeping the dimensions of
the rectangle, including zero dimensions, makes the rule applicable
to all the boxes used in Section~\ref{sec:paths}.

\begin{lemma}\label{lem:rect}
For $d>r\ge1$ the set $\B_{d,r}$ admits a weight-preserving involution
that reverses the sign away from the pairs in \eqref{eq:modfixed}.
It preserves both $k+\ell(\pi)$ and the sum of the indices
$(b-r)/d$ over parts $b$ of $\pi$.
\end{lemma}
\begin{proof}
Write the parts as $da_i+r$ with
$k\ge a_1\ge\cdots\ge a_\ell\ge0$. View $(a_i)$ as a Ferrers diagram in
an $\ell$ by $k$ rectangle, retaining zero rows. For each marked value
$t<k$, mark the first row of length $t$. The weight and sign are
\begin{equation}\label{eq:rectwt}
 r(k+\ell)+d\sum_{i=1}^\ell a_i,\qquad (-1)^\ell .
\end{equation}
Let $x=a_\ell$ if $\ell>0$, and $x=k$ if $\ell=0$. Let $y$ be the number
of full rows, so $y=\ell$ when $k=0$.

\smallskip\noindent
\emph{Transposition.}
Let $T$ transpose the rectangle and its diagram. Its row lengths
are $h_1,\ldots,h_k$, where $h_i=\#\{j:a_j\ge i\}$ and $h_0=\ell$.
Transfer a mark at length $t$ to row $t+1$. Since
$h_t-h_{t+1}$ is the positive multiplicity of $t$, that row is the
first of its length and has length less than $\ell$. On transposing
again, the mark goes to row $h_{t+1}+1$, the first original row
of length $t$. Thus $T^2=1$. It interchanges $x,y$ and preserves
the sum $k+\ell$ and the area $\sum_i a_i$. If $k+\ell$ is odd we use $T$,
which changes the parity of the number of rows.

\smallskip\noindent
\emph{Holding out the bottom row.}
Suppose now that $k+\ell$ is even. Where specified below, define $S$
by holding out the bottom row, transposing the remaining rectangle
by $T$, then appending the held row at the bottom with its mark,
if any. The dimensions change according to
\[
 (k,\ell)\longmapsto(k',\ell')=(\ell-1,k+1).
\]
The sum $k+\ell$ and the area $\sum_i a_i$ are preserved, and the sign
changes. Whenever both the row and its mark are admissible, removing
that last row and repeating the transposition undoes the operation.

For a nonempty list let $u$ be the multiplicity of its shortest
length. The following table specifies the cases paired directly by
$S$. Each column uses the parameters of the object in that column.
\begin{equation}\label{eq:recttable}
\begin{array}{rcl}
 x<y,\ u=1 &\longleftrightarrow&x<y,\ u=1,\\
 x<y,\ u>1 &\longleftrightarrow&x=y<k,\ u=1,\ \text{unmarked minimum},\\
 x=y<k,\ u>1 &\longleftrightarrow&x=y<k,\ u>1 .
\end{array}
\end{equation}

To verify this table, first suppose $x<k$. After removal the last
column of the remaining diagram has height $y$, so its transpose
has shortest row of length $y$. For $x<y$ the held row fits strictly
below it and $x<\ell-1$ because $y\le \ell-1$. Any mark on the held row
is therefore legal. For $x=y<k$ the row fits with equality, so it
must be unmarked. If $u>1$ this is automatic, since only the first
row of a given length can be marked. If $x=k<y$, all rows are full,
so $y=\ell$ and parity gives $\ell\ge k+2$. The held row again fits
strictly, including when $k=0$ and the transpose has no rows.

For the new parameters, set $z=a_{\ell-1}$ when $\ell>1$ and $z=k$ when
$\ell=1$. The full rows in the transposed remainder correspond to the
columns through all its original rows. Consequently
\begin{equation}\label{eq:newy}
 x'=x,\qquad y'=z+\mathbf{1}_{\{x=\ell-1\}}.
\end{equation}
In the strict case $x<y$ the new minimum is unique. Here $x<\ell-1$,
so $y'=x$ exactly when the old minimum was repeated. In this event
the held row has no mark. In the equality case $x=y<k$ the new
minimum repeats. If the original minimum was unique then $z>x$.
Otherwise $z=x$ and $\ell\ge x+2$, since there are $x$ full rows
and at least two shortest rows. Formula~\eqref{eq:newy} now gives
all three lines of \eqref{eq:recttable}.

\smallskip\noindent
\emph{The remaining cases.}
For $x>y$, the transpose lies in the strict case with $x<y$ in its own coordinates. If that minimum is unique, use $TST$.
The first line of \eqref{eq:recttable} shows that this operation
stays in the same class and is involutive.

If the transposed minimum repeats, apply $T$, then $S$, and mark the
unique shortest row. The second line of \eqref{eq:recttable} shows
that the result has $x=y<k$ and a unique marked minimum. Conversely,
from such an equality case remove the mark, apply $S$, and then
apply $T$. These operations are inverse. A mark has no separate
weight or sign, and $T$ preserves the sign when $k+\ell$ is even.
Each rule therefore changes the sign exactly once.

For clarity, when $k+\ell$ is even and exactly one dimension is zero,
the paired objects in part notation are
\[
\begin{aligned}
 (0,(r^\ell))&\longleftrightarrow(\ell-1,(r))&& (\ell>0\text{ even}),\\
 (k,\emp)&\longleftrightarrow(k-1,(\overline r))&& (k>0\text{ even}).
\end{aligned}
\]
Only $x=y=k$ remains. Then every row is full and $\ell=k$, including
the empty square. No mark is allowed. Writing $j=k=\ell$ gives precisely
\eqref{eq:modfixed} by \eqref{eq:rectwt}.
\end{proof}


\begin{thebibliography}{9}
\bibitem{AE}
G.~E. Andrews and M.~El Bachraoui,
\emph{The corners of Ramanujan: partial- and false-theta companions to
third-order mock theta functions}, preprint (2026),
\href{https://arxiv.org/abs/2610.25380v1}{arXiv:2610.25380v1 [math.CO]}.

\bibitem{Burson}
H.~E. Burson,
\emph{A bijective proof of a false theta function identity from
Ramanujan's lost notebook}, Ann. Comb. \textbf{23} (2019), 579--588.
\doi{10.1007/s00026-019-00454-7}.

\bibitem{CHL}
W.~Y.~C. Chen, Q.-H. Hou and A.~Lascoux,
\emph{An involution for the Gauss identity},
J. Combin. Theory Ser. A \textbf{102} (2003), 309--320.
\doi{10.1016/S0097-3165(03)00043-8}.

\bibitem{FK}
I.~Fischer and M.~Konvalinka,
\emph{A bijective proof of the ASM theorem, Part I: The operator formula},
Electron. J. Combin. \textbf{27} (2020), no.~3, Paper No.~3.35, 29~pp.
\doi{10.37236/9082}.

\bibitem{GM}
A.~M. Garsia and S.~C. Milne,
\emph{Method for constructing bijections for classical partition identities},
Proc. Natl. Acad. Sci. USA \textbf{78} (1981), 2026--2028.
\doi{10.1073/pnas.78.4.2026}.

\bibitem{Glaisher}
J.~W.~L. Glaisher, \emph{A theorem in partitions},
Messenger Math. \textbf{12} (1883), 158--170.

\bibitem{JK}
G.~James and A.~Kerber, \emph{The Representation Theory of the Symmetric
Group}, Encyclopedia of Mathematics and its Applications, vol.~16,
Addison-Wesley, Reading, MA, 1981.

\bibitem{JS}
J.~T. Joichi and D.~Stanton, \emph{Bijective proofs of basic
hypergeometric series identities}, Pacific J. Math. \textbf{127} (1987),
103--120.
\end{thebibliography}
\end{document}